\documentclass[12pt]{article}
\usepackage[a4paper,left=22mm,right=22mm,top=27mm,bottom=27mm]{geometry}
\usepackage{amsmath,amssymb,amsthm}
\usepackage{tikz}
\usetikzlibrary{decorations.markings}
\usepackage[colorlinks=true,linkcolor=red,citecolor=blue,urlcolor=blue]{hyperref}
\hypersetup{pdftitle={Rainbow pancyclicity in a graph collection under Ore's condition}}
\newtheorem{theorem}{Theorem}[section]
\newtheorem{lemma}{Lemma}[section]
\newtheorem{corollary}{Corollary}[section]
\newtheorem{problem}{Problem}[section]
\newtheorem{definition}{Definition}[section]
\newtheorem{claim}{Claim}[section]

\DeclareMathOperator{\im}{im}
\theoremstyle{definition}
\newtheorem{remark}{Remark}[section]
\newcommand{\col}{\mathop{\it col}\nolimits}
\title{Rainbow pancyclicity in a graph collection under Ore's condition\thanks{The work is supported by NSFC(12671401). E-mail: menghanma664@163.com (M. Ma), guobuze3@gmail.com (B. Guo), qliu@fzu.edu.cn (Q. Liu), yhong@fzu.edu.cn (Y. Hong).}}

\author{Menghan Ma$^a$, Buze Guo$^a$, Qinghai Liu$^{a,c}$\footnote{Corresponding author.}, Yanmei Hong$^{b,c}$\\[1mm]
{\small \it
$^a$Center for Discrete Mathematics, Fuzhou University, Fuzhou, Fujian, 350108 China}\\
{\small \it
$^b$School of Mathematics and Statistics, Fuzhou University, Fuzhou, Fujian, 350108 China}\\
{\small \it
$^c$Key Laboratory for Operations Research and Cybernetics of Fujian Universities}
}

\date{}
\begin{document}
\maketitle

\begin{abstract}
Let ${\bf{G}}=\{G_1,\ldots,G_n\}$ be a collection of not necessarily
distinct $n$-vertex graphs with the same vertex set $V$, where
$n\ge3$. A cycle $C$ with $V(C)\subseteq V$ is called {\it rainbow}
in ${\bf{G}}$ if there exists an injection $\phi:E(C)\to[n]$ such that
$e\in E(G_{\phi(e)})$ for each $e\in E(C)$. The graph collection
${\bf{G}}$ is said to be {\it rainbow pancyclic} if there exists a
rainbow $k$-cycle in ${\bf{G}}$ for every integer $k\in[3,n]$.
In this paper, we prove that if each $G_i$ satisfies Ore's
condition, i.e., $d_{G_i}(x)+d_{G_i}(y)\ge n$ for any two distinct
nonadjacent vertices $x,y$ in $G_i$, then either ${\bf{G}}$ is rainbow
pancyclic or $n$ is even and $G_1=\cdots=G_n=K_{n/2,n/2}$.
The degree sum condition is best possible.

\end{abstract}

\section{Introduction}

Let ${\bf{G}}=\{G_1,\ldots,G_s\}$ be
a collection of not necessarily distinct graphs with the same
vertex set $V$. For a graph $H$ with $V(H)\subseteq V$ and
$|E(H)|\le s$, if there exists an injection $\phi:E(H)\to[s]$ such
that $e\in E(G_{\phi(e)})$ for each $e\in E(H)$, then we say that
$H$ is a {\it partial ${\bf{G}}$-transversal} if $|E(H)|<s$ and a
{\it ${\bf{G}}$-transversal} if $|E(H)|=s$. In either case, we say that
$H$ is {\it rainbow} in ${\bf{G}}$ and call $\phi(e)$ the color of $e$.
The members of ${\bf{G}}$ are distinguished by their indices. For
more results on transversals in graph collections, we
refer the reader to the survey of Sun et al.~\cite{SunWangWei}.

A path (cycle) of order $\ell$ is referred to as an {\it $\ell$-path}
(an {\it $\ell$-cycle}), respectively. Let $G$ be a graph of order
$n\ge3$. A path (cycle) in $G$ containing all the vertices of $G$
is called a {\it Hamiltonian path} (a {\it Hamiltonian cycle}).
The graph $G$ is said to be {\it pancyclic} if there exists a
$k$-cycle in $G$ for every integer $k\in[3,n]$. Let $\delta(G)$
denote the minimum degree of $G$ and $\sigma_2(G)$ the minimum
degree sum of any two distinct nonadjacent vertices in $G$.
If $G$ is complete, let $\sigma_2(G)=+\infty$.

In 1952, Dirac~\cite{Dirac} proved that if $\delta(G)\ge n/2$,
then $G$ contains a Hamiltonian cycle. In 1960, Ore~\cite{Ore}
generalized Dirac's theorem by replacing $\delta(G)\ge n/2$ with
$\sigma_2(G)\ge n$. Under the same degree sum condition, Bondy
obtained the following result in 1971.

\begin{theorem}[\cite{Bondy}]\label{thm:bondy}
Let $G$ be a graph of order $n\ge3$. If $\sigma_2(G)\ge n$, then
either $G$ is pancyclic or $n$ is even and $G=K_{n/2,n/2}$.
\end{theorem}

Bondy~\cite{BondyMeta} proposed the meta-conjecture that almost
every nontrivial sufficient condition for the Hamiltonicity of a
graph also guarantees its pancyclicity, except possibly for a
simple family of graphs.

Let ${\bf{G}}=\{G_1,\ldots,G_n\}$ be a collection of not necessarily
distinct $n$-vertex graphs with the same vertex set $V$, where
$n\ge3$. We say that ${\bf{G}}$ is {\it rainbow pancyclic} if there
exists a rainbow $k$-cycle in ${\bf{G}}$ for every integer $k\in[3,n]$.
In 2020, Joos and Kim~\cite{JoosKim} confirmed a conjecture of
Aharoni~\cite{Aharoni} and obtained a rainbow version of Dirac's
theorem. They proved that if $\delta(G_i)\ge n/2$ for each
$i\in[n]$, then ${\bf{G}}$ contains a rainbow Hamiltonian cycle.
Under the same minimum degree condition, Li et al.~\cite{LiLiLiPan}
proved that either ${\bf{G}}$ is rainbow pancyclic or $n$ is even and
$G_1=\cdots=G_n=K_{n/2,n/2}$.

Note that $\delta(G_i)\ge n/2$ implies $\sigma_2(G_i)\ge n$ for
each $i\in[n]$. It is natural to ask whether the above two results
still hold if we replace the minimum degree condition with
$\sigma_2(G_i)\ge n$ for each $i\in[n]$. Bradshaw~\cite{Bradshaw}
and Li et al.~\cite{LiLiLi} raised the question of extending Ore's
theorem to graph collections. The following formulation appears
in the survey of Sun et al.~\cite{SunWangWei} and in the papers of
Li and Luo~\cite[Question~1.4]{LiLuo} and
Li et al.~\cite[Conjecture~1.1]{LiWangYan}.

\begin{problem}\label{prob:ham}
Let $n\ge3$ and let ${\bf{G}}=\{G_1,\ldots,G_n\}$ be a collection of
not necessarily distinct $n$-vertex graphs with the same vertex
set $V$. If $\sigma_2(G_i)\ge n$ for each $i\in[n]$, does ${\bf{G}}$
contain a rainbow Hamiltonian cycle?
\end{problem}

In 2023, Li et al.~\cite{LiLiLi} obtained an Ore-type condition
for the existence of a rainbow Hamiltonian path
(see Corollary~\ref{cor:ham-path}). Under the condition in
Problem~\ref{prob:ham}, Li and Luo~\cite[Corollary~1.6]{LiLuo}
proved that either ${\bf{G}}$ contains a rainbow Hamiltonian cycle or
for any two distinct vertices $x,y\in V$, there exists a rainbow
Hamiltonian path joining $x$ and $y$ in ${\bf{G}}$.

In the latter case, let $P$ be a rainbow Hamiltonian path joining
$x$ and $y$ in ${\bf{G}}$ with a corresponding injection
$\phi:E(P)\to[n]$. Let $\{i\}=[n]\setminus\im(\phi)$, where
$\im(\phi)$ denotes the image of $\phi$. Note that the ends of
$P$ can be prescribed in this case, while the unused color $i$
is not specified in Corollary~1.6 of Li and Luo. The injection
$\phi$ extends to a rainbow coloring of $P+xy$ if
and only if $xy\in E(G_i)$. Therefore, if all the graphs in
${\bf{G}}$ share an edge, we may choose $x$ and $y$ to be its ends.
In this case, $P+xy$ is
a rainbow Hamiltonian cycle in ${\bf{G}}$, as observed by Li and
Luo~\cite[Section~3]{LiLuo}.

For each $x\in V$, let $\delta_{\bf{G}}(x)=\min_{i\in[n]}d_{G_i}(x)$.
Liu et al.\ (see~\cite[Theorem~1.5]{LiWangYan}) proved that ${\bf{G}}$
contains a rainbow Hamiltonian cycle under the stronger condition that
$\delta_{\bf{G}}(x)+\delta_{\bf{G}}(y)\ge n$ for any two distinct
vertices $x,y\in V$ that are nonadjacent in at least one of
$G_1,\ldots,G_n$.
Under the same condition, Li et al.~\cite[Corollary~1.1]{LiWangYan}
proved that either ${\bf{G}}$ is rainbow pancyclic or $n$ is even and
$G_1=\cdots=G_n=K_{n/2,n/2}$.

For any two distinct vertices $x,y\in V$, let $m_{\bf{G}}(x,y)$
denote the minimum order of a rainbow path joining $x$ and $y$
in ${\bf{G}}$. If there is no such path, let $m_{\bf{G}}(x,y)=+\infty$.
For $n\ge4$, Chen and Lin~\cite{ChenLin} obtained the same
conclusion by assuming that each $G_i$ is $2$-connected and
requiring the above degree sum condition only for pairs $x,y$
with $m_{\bf{G}}(x,y)\le3$. Chen and Zhang~\cite{ChenZhang} proved
that the same conclusion holds if ${\bf{G}}$ contains a rainbow
Hamiltonian cycle and
$\sum_{x\in V}\delta_{\bf{G}}(x)\ge\lceil n^2/2\rceil-1$.

Note that in Problem~\ref{prob:ham}, if $xy\notin E(G_i)$, then
both degrees are taken in $G_i$. However, $\delta_{\bf{G}}(x)$ and
$\delta_{\bf{G}}(y)$ may be attained in different graphs. We give
the following example to illustrate the difference.

Let $V=[n]$, where $n\ge5$. For each $i\in[n]$, let $G_i$ be
obtained from the complete graph on $V\setminus\{i\}$ by joining
$i$ to $i+1$ and $i+2$, where the indices are taken modulo $n$.
Clearly, $\sigma_2(G_i)=2+(n-2)=n$ for each $i\in[n]$ and
$\delta_{\bf{G}}(x)=2$ for each $x\in V$. For any two distinct
vertices $x,y\in V$, we have $xy\in E(G_i)$ for each
$i\in[n]\setminus\{x,y\}$. Since $n\ge5$, $xy$ belongs to at most
one of $E(G_x)$ and $E(G_y)$. Thus no edge is shared by all the
graphs in ${\bf{G}}$, and $m_{\bf{G}}(x,y)=2$ for any two distinct
vertices $x,y\in V$.
However, $\delta_{\bf{G}}(x)+\delta_{\bf{G}}(y)=4<n$ and
$\sum_{x\in V}\delta_{\bf{G}}(x)=2n<\lceil n^2/2\rceil-1$.

Recently, Li and Li~\cite[Theorem~1.1]{LiLiOre} solved
Problem~\ref{prob:ham}. We obtained the same result independently
(see Theorem~\ref{thm:ham}). Both proofs use color exchanges and
switches on Hamiltonian cycles. Our proof in Section~\ref{sec:spanning}
uses a different extremal argument.

Under the condition in Problem~\ref{prob:ham}, we further obtain
the following rainbow version of Theorem~\ref{thm:bondy},
which generalizes the results in~\cite{LiLiLiPan}
and~\cite[Corollary~1.1]{LiWangYan}.

\begin{theorem}\label{thm:spectrum}
Let $n\ge3$ and let ${\bf{G}}=\{G_1,\ldots,G_n\}$ be a collection of
not necessarily distinct $n$-vertex graphs with the same vertex
set $V$. If $\sigma_2(G_i)\ge n$ for each $i\in[n]$, then either
${\bf{G}}$ is rainbow pancyclic or $n$ is even and
$G_1=\cdots=G_n=K_{n/2,n/2}$.
\end{theorem}

Here $G_1=\cdots=G_n=K_{n/2,n/2}$ means that there exists a
partition $(A,B)$ of $V$ with $|A|=|B|=n/2$ such that $G_i=K_{A,B}$
for each $i\in[n]$, where $K_{A,B}$ is the complete bipartite
graph with vertex bipartition $(A,B)$.

In Lemma~\ref{lem:descent}, we prove the following result on
shortening rainbow cycles.
Let ${\bf{G}}$ satisfy the conditions of Theorem~\ref{thm:spectrum} and
suppose that ${\bf{G}}$ does not consist of $n$ copies of the same
balanced complete bipartite graph. For any rainbow $r$-cycle $C$
in ${\bf{G}}$ with $r\in[4,n]$, there exists a rainbow $(r-1)$-cycle
$C'$ in ${\bf{G}}$ such that $|V(C')\setminus V(C)|\le2$. This bound is
best possible even when $G_1=\cdots=G_n$ (see Remark~\ref{rem:outside}).

\section{Preliminaries}\label{sec:preliminaries}

In this section, we introduce some notation and definitions that
will be used in the proofs of our main results. All graphs
considered in this paper are finite, simple and undirected.
For positive integers $a\le b$, let $[a]=\{1,2,\ldots,a\}$ and
$[a,b]=\{a,a+1,\ldots,b\}$. Let $\phi:A\to B$ be a map and let
$S\subseteq A$. We use $\phi|_S$ to denote the map on $S$
defined by $(\phi|_S)(x)=\phi(x)$ for each $x\in S$.
For any terminology and notation not defined here, we refer the reader to Bondy and
Murty~\cite{BondyMurty}.

For a vertex $u$ of a graph $G$, the set of neighbors of $u$ in
$G$ is denoted by $N_G(u)$ and $d_G(u)=|N_G(u)|$ is the degree of
$u$ in $G$. For $S\subseteq V(G)$, let $G[S]$ denote the subgraph
of $G$ induced by $S$. Let $N_G(u,S)=N_G(u)\cap S$ and
$d_G(u,S)=|N_G(u,S)|$. For a graph $H$ with $V(H)\subseteq V(G)$,
we use $N_G(u,H)$ and $d_G(u,H)$ to denote $N_G(u,V(H))$ and
$d_G(u,V(H))$, respectively.

We denote the complete graph of order $n$ by $K_n$ and the
complete bipartite graph with parts of sizes $p$ and $q$ by
$K_{p,q}$.

For a path or a cycle $H$, we use $|H|$ to denote its order,
i.e., $|H|=|V(H)|$. For a path $P=u_1u_2\cdots u_s$, we denote
the subpath of $P$ from $u_i$ to $u_j$ by $u_iPu_j$, where
$i,j\in[s]$. For any two distinct vertices $v_i,v_j$ on a cycle
$C=v_1v_2\cdots v_rv_1$, we denote the forward and backward
paths on $C$ from $v_i$ to $v_j$ by
$v_iCv_j=v_iv_{i+1}\cdots v_j$ and
$v_iC^{-}v_j=v_iv_{i-1}\cdots v_j$, respectively, where the
subscripts are taken modulo $r$. If $i=j$, both paths consist
of the single vertex~$v_i$.

We shall use the following result of Li et al.\ in the proof of
Theorem~\ref{thm:ham}.

\begin{corollary}[{\cite[Corollary~2.2]{LiLiLi}}]\label{cor:ham-path}
Let ${\bf{G}}=\{G_1,\ldots,G_n\}$ be a collection of not necessarily
distinct $n$-vertex graphs with the same vertex set $V$.
If $\sigma_2(G_i)\ge n-1$ for each $i\in[n]$, then ${\bf{G}}$ contains
a rainbow Hamiltonian path.
\end{corollary}

Throughout Sections~\ref{sec:preliminaries}--\ref{sec:descent},
let ${\bf{G}}=\{G_1,\ldots,G_n\}$ be a collection of not necessarily
distinct $n$-vertex graphs with the same vertex set $V$, where
$n\ge3$ and $\sigma_2(G_i)\ge n$ for each $i\in[n]$. For any two
distinct vertices $x,y\in V$, let $e=xy$ and
$\col(e)=\{i\in[n]:e\in E(G_i)\}$. For each $i\in[n]$, let
$s_i(e)=d_{G_i}(x)+d_{G_i}(y)$. Let $\chi_i(e)=1$ if
$i\in\col(e)$ and $\chi_i(e)=0$ otherwise.
By the definition of $\sigma_2(G_i)$, the following holds for each $i\in[n]$.
\begin{equation}\label{eq:layer-ore}
 \text{If } i\notin\col(e),\text{ then } s_i(e)\ge n.
\end{equation}

Now we consider a Hamiltonian cycle $C$ in the complete graph
on $V$. Note that $\col(e)$ may be empty for some $e\in E(C)$.
Fix a direction of $C$ and let $t=xy$ and $q=uv$ be two distinct
edges of $C$ in this direction. Let $X_q=xu$ and $Y_q=yv$.

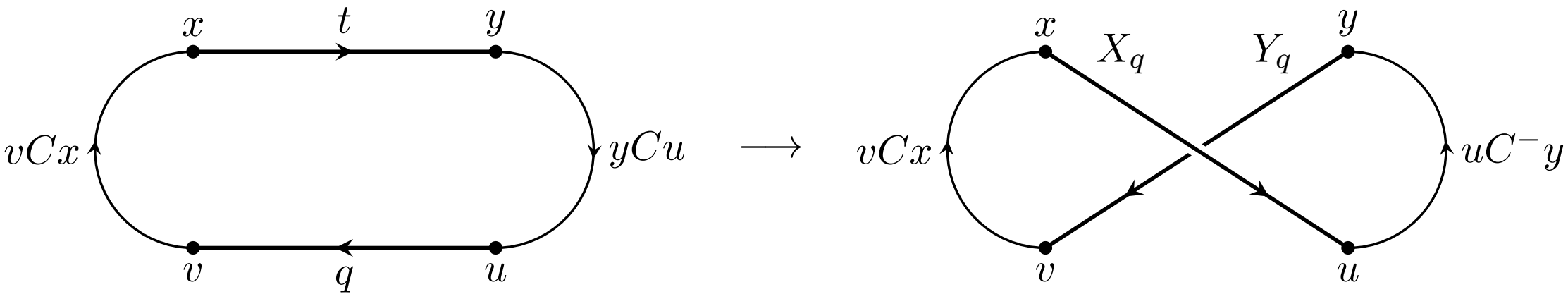
\begin{figure}[htbp]
\centering
\begin{tikzpicture}[
  font=\small, every node/.style={inner sep=2pt},
  along/.style={postaction={decorate},decoration={markings,
    mark=at position #1 with {\arrow{stealth}}}},
  path arc/.style={line width=.65pt,along=.53},
  switch edge/.style={line width=1.05pt}
]
  \foreach \s/\p in {-4/L,4/R}{
    \begin{scope}[xshift=\s cm]
      \coordinate (\p x) at (-1.42,.92);
      \coordinate (\p y) at ( 1.42,.92);
      \coordinate (\p u) at ( 1.42,-.92);
      \coordinate (\p v) at (-1.42,-.92);
      \draw[path arc] (\p v) arc (-90:-270:.92);
      \node[left] at (-2.4,0) {$vCx$};
    \end{scope}
  }
  \draw[path arc] (Ly) arc (90:-90:.92);
  \node[right] at (-1.6,0) {$yCu$};
  \draw[switch edge,along=.53] (Lx) -- node[above=2.5pt] {$t$} (Ly);
  \draw[switch edge,along=.53] (Lu) -- node[below=2.5pt] {$q$} (Lv);
  \node at (0,0) {$\longrightarrow$};
  \draw[path arc] (Ru) arc (-90:90:.92);
  \node[right] at (6.4,0) {$uC^{-}y$};
  \draw[switch edge,along=.74] (Ry) -- (Rv);
  \draw[switch edge,preaction={draw=white,line width=4pt},along=.74]
    (Rx) -- (Ru);
  \node at (3.29,.9) {$X_q$};
  \node at (4.71,.9) {$Y_q$};
  \foreach \p in {L,R}{
    \foreach \a/\pos in {x/above,y/above,u/below,v/below}
      \fill (\p\a) circle (1.8pt) node[\pos=2pt] {$\a$};
  }
\end{tikzpicture}
\caption{A switch of $t$ and $q$ on $C$ when they have no common end.}
\label{fig:switch}
\end{figure}

By deleting $t,q$ and adding $X_q,Y_q$, we obtain a Hamiltonian
cycle $xuC^{-}yvCx$. We call this operation a {\it switch} of
$t$ and $q$ (see Figure~\ref{fig:switch}). If $t$ and $q$ have
a common end, then
$\{X_q,Y_q\}=\{t,q\}$. Otherwise, $x$ and $u$ are nonconsecutive
on $C$, as are $y$ and $v$. Thus $X_q,Y_q\notin E(C)$ in this
case. In either case, $\{X_q,Y_q\}\cap(E(C)\setminus\{t,q\})=\emptyset$.

For each $b\in[n]$, we have
\begin{equation}\label{eq:conserve}
 s_b(X_q)+s_b(Y_q)=s_b(t)+s_b(q)
\end{equation}
and
\begin{equation}\label{eq:count-switch}
 \sum_{q\in E(C)\setminus\{t\}}
 \bigl(\chi_b(X_q)+\chi_b(Y_q)\bigr)=s_b(t).
\end{equation}
Clearly, both sides of \eqref{eq:conserve} are equal to
$d_{G_b}(x)+d_{G_b}(y)+d_{G_b}(u)+d_{G_b}(v)$. If $t$ and $q$
have a common end, its degree is counted twice on each side.
For $q=uv\in E(C)\setminus\{t\}$, each vertex of
$V\setminus\{x\}$ occurs exactly once as $u$ and each vertex of
$V\setminus\{y\}$ occurs exactly once as $v$. Thus the left-hand
side of \eqref{eq:count-switch} is equal to
$d_{G_b}(x)+d_{G_b}(y)=s_b(t)$.

\section{Rainbow Hamiltonian cycles}\label{sec:spanning}

In this section, we prove that ${\bf{G}}$ contains a rainbow Hamiltonian
cycle. Let $P$ be a rainbow Hamiltonian path
in ${\bf{G}}$ with ends $x,y$ and a corresponding injection
$\phi:E(P)\to[n]$. Let $\{i\}=[n]\setminus\im(\phi)$ and $t=xy$.
If $i\in\col(t)$, then $P+t$ is a rainbow Hamiltonian cycle in ${\bf{G}}$.

Now we assume that $i\notin\col(t)$. Let $C=P+t$ be a Hamiltonian
cycle in the complete graph on $V$. For a given $a\in\im(\phi)$,
we consider those edges $q\in E(P)$ for which there exists a
bijection $\phi':E(P)\setminus\{q\}\to[n]\setminus\{a,i\}$ such
that $\phi'(e)\in\col(e)$ for each $e\in E(P)\setminus\{q\}$.
For any such $q$, if $X_q\in E(G_a)$ and $Y_q\in E(G_i)$, or
$X_q\in E(G_i)$ and $Y_q\in E(G_a)$, then by switching $t$ and
$q$ on $C$, we obtain a rainbow Hamiltonian cycle in ${\bf{G}}$.
Motivated by this, we give the following definition.

\begin{definition}\label{def:triple}
Let $C$ be a Hamiltonian cycle in the complete graph on $V$ and
let $E(C)=R\cup\{t\}\cup Q$, where $R$, $\{t\}$ and $Q$ are
pairwise disjoint, $R\ne\emptyset$ and $Q$ may be empty.
We call $(R,t,Q)$ a {\it triple} if there exist an ordering
$e_1,\ldots,e_m$ of the edges of $R$, a color $i\in[n]$ and a
bijection $\phi:E(C)\setminus\{t\}\to[n]\setminus\{i\}$ satisfying
the following two conditions.
\begin{itemize}
\item[\normalfont (i)] $\phi(e)\in\col(e)$ for each $e\in E(C)\setminus\{t\}$.
\item[\normalfont (ii)] For each $2\le j\le m$, there exists
$h\in[j-1]$ such that $\phi(e_j)\in\col(e_h)$.
\end{itemize}
\end{definition}

Note that the ordering $e_1,\ldots,e_m$ need not be the order in
which the edges of $R$ appear on $C$. For each triple $(R,t,Q)$
considered in this section, we fix an ordering $e_1,\ldots,e_m$
of the edges of $R$. We also fix a corresponding bijection $\phi$
satisfying \textup{(i)} and \textup{(ii)} of Definition~\ref{def:triple}.
Let $a=\phi(e_1)$. We say that
$(R,t,Q)$ is {\it good} with respect to this choice if $s_a(t)\ge n$.

We first show that for each $j\in[m]$, the map $\phi|_Q$ can be
extended to a bijection
$\phi_j:E(C)\setminus\{t,e_j\}\to[n]\setminus\{a,i\}$
such that $\phi_j(e)\in\col(e)$ for each $e\in E(C)\setminus\{t,e_j\}$
and $\phi_j(e_k)=\phi(e_k)$ for each $j<k\le m$.

We prove the above assertion by induction on $j$. If $j=1$, then
$\phi_1=\phi|_{E(C)\setminus\{t,e_1\}}$ is the desired bijection
since $\phi(e_1)=a$. Suppose that $j\ge2$ and the assertion holds
for each $h\in[j-1]$. By \textup{(ii)} of
Definition~\ref{def:triple}, there exists $h\in[j-1]$ such that
$\phi(e_j)\in\col(e_h)$. Since $h<j$, by the induction hypothesis
we have $\phi_h(e_j)=\phi(e_j)$. Then $\phi_h(e_j)\in\col(e_h)$. Let
$\phi_j(e_h)=\phi_h(e_j)$ and $\phi_j(e)=\phi_h(e)$ for each
$e\in E(C)\setminus\{t,e_h,e_j\}$. Then $\phi_j$ is a bijection
with $\im(\phi_j)=\im(\phi_h)=[n]\setminus\{a,i\}$ and
$\phi_j(e)\in\col(e)$ for each $e\in E(C)\setminus\{t,e_j\}$.
Moreover, $\phi_j(e)=\phi(e)$ for each $e\in Q$ and
$\phi_j(e_k)=\phi(e_k)$ for each $j<k\le m$. Thus, the assertion
holds.

\begin{theorem}[{see also~\cite[Theorem~1.1]{LiLiOre}}]\label{thm:ham}
Let $n\ge3$ and let ${\bf{G}}=\{G_1,\ldots,G_n\}$ be a collection of
not necessarily distinct $n$-vertex graphs with the same vertex
set $V$. If $\sigma_2(G_i)\ge n$ for each $i\in[n]$, then ${\bf{G}}$
contains a rainbow Hamiltonian cycle.
\end{theorem}
\begin{proof}
Suppose to the contrary that ${\bf{G}}$ contains no rainbow Hamiltonian
cycle. By Corollary~\ref{cor:ham-path}, ${\bf{G}}$ contains a rainbow
Hamiltonian path $P$. Let $x$ and $y$ be the ends of $P$ and let
$\phi:E(P)\to[n]$ be a corresponding injection. Let $t=xy$ and
$\{i\}=[n]\setminus\im(\phi)$. Then $C=P+t$ is a Hamiltonian
cycle in the complete graph on $V$ and $\phi$ is a bijection from
$E(C)\setminus\{t\}$ to $[n]\setminus\{i\}$. Since $C$ is not
rainbow in ${\bf{G}}$, we have $i\notin\col(t)$ and hence $s_i(t)\ge n$
by~\eqref{eq:layer-ore}.

For any $e_1\in E(P)$, let $R=\{e_1\}$ and $Q=E(P)\setminus R$.
Since $\phi(e)\in\col(e)$ for each $e\in E(P)$, condition
\textup{(i)} of Definition~\ref{def:triple} holds. Condition
\textup{(ii)} holds trivially since $|R|=1$. Thus $(R,t,Q)$ is
a triple on $C$.

We now choose $P$, $\phi$ and $e_1\in E(P)$ to maximize $s_a(t)$,
where $a=\phi(e_1)$.

\begin{claim}\label{cl:good}
The triple $(R,t,Q)$ obtained from this choice is good.
\end{claim}
\begin{proof}
Suppose to the contrary that $s_a(t)<n$. By the choice of $e_1$,
we have $s_{\phi(q)}(t)\le s_a(t)<n$ for each $q\in E(P)$.
It follows from \eqref{eq:layer-ore} that $\phi(q)\in\col(t)$
for each $q\in E(P)$.

If $i\in\col(q)$ for some $q\in E(P)$, then by assigning color
$i$ to $q$ and color $\phi(q)$ to $t$, we obtain a rainbow
Hamiltonian cycle $C$ in ${\bf{G}}$, a contradiction. Thus
$i\notin\col(q)$ for each $q\in E(P)$. By \eqref{eq:layer-ore},
we have $s_i(q)\ge n$ for each $q\in E(P)$.
By \eqref{eq:count-switch}, we have
\[
 \sum_{q\in E(P)}\bigl(\chi_i(X_q)+\chi_i(Y_q)\bigr)
 =s_i(t)\ge n>n-1=|E(P)|.
\]
Thus, there exists an edge
$q\in E(P)$ such that $\chi_i(X_q)+\chi_i(Y_q)=2$, i.e.,
$i\in\col(X_q)\cap\col(Y_q)$. By \eqref{eq:conserve}, we have
$s_i(X_q)+s_i(Y_q)=s_i(t)+s_i(q)\ge2n$.
Since reversing the direction of $C$ interchanges $X_q$ and $Y_q$,
we may assume that $s_i(Y_q)\ge n$. Let $C'$ be the Hamiltonian
cycle obtained from $C$ by switching $t$ and $q$. Let $P'=C'-Y_q$.
Define $\phi':E(P')\to[n]$ by letting $\phi'(X_q)=i$ and
$\phi'(e)=\phi(e)$ for each $e\in E(P)\setminus\{q\}$.
Since $i\in\col(X_q)$ and $i\notin\im(\phi)$, $P'$ is a rainbow
Hamiltonian path in ${\bf{G}}$ with corresponding injection $\phi'$.
Since $Y_q$ joins the two ends of $P'$, the choice of $P'$, $\phi'$
and $X_q$ gives $s_{\phi'(X_q)}(Y_q)=s_i(Y_q)\ge n>s_a(t)$,
contradicting the maximality of $s_a(t)$.
\end{proof}

By Claim~\ref{cl:good}, we may choose a good triple $(R,t,Q)$ on
a Hamiltonian cycle $C$ such that $|R|$ is as large as possible.
Subject to this, we choose $(R,t,Q)$ such that $|F|$ is as large
as possible, where $F=\{q\in Q:a\in\col(q)\}$.
Here the choice is made over all Hamiltonian cycles in the
complete graph on $V$, all triples on these cycles and all
corresponding orderings and bijections. Note that if $(R',D,Q')$
is a triple with $|R'|>|R|$ and the first edge in the ordering
of $R'$ has color $b$, then $s_b(D)<n$ by the maximality of
$|R|$, which implies $b\in\col(D)$ by \eqref{eq:layer-ore}.

For each $q\in E(C)\setminus\{t\}$, let
$B(q)=\sum_{b\in\{a,i\}}\bigl(\chi_b(X_q)+\chi_b(Y_q)\bigr)$.
Since $(R,t,Q)$ is good, we have $s_a(t)\ge n$ even if
$a\in\col(t)$. As before, $i\notin\col(t)$ and hence $s_i(t)\ge n$.
Thus, by
\eqref{eq:count-switch}, we obtain
\begin{equation}\label{eq:cut-total}
 \sum_{q\in E(C)\setminus\{t\}}B(q)=s_a(t)+s_i(t)\ge2n.
\end{equation}

\begin{claim}\label{cl:switch}
Let $q\in E(C)\setminus\{t\}$ and $k=\phi(q)$. If $B(q)\ge3$,
then $q\in F$, $B(q)=3$ and $s_k(t)<n<s_k(q)$.
\end{claim}
\begin{proof}
Since $B(q)\ge3$, at least one of $X_q$ and $Y_q$ belongs to both
$G_a$ and $G_i$. Reversing the direction of $C$ if necessary, we
may assume that $\{a,i\}\subseteq\col(X_q)$. Then
$\col(Y_q)\cap\{a,i\}\ne\emptyset$. Let $C'$ be the Hamiltonian
cycle obtained from $C$ by switching $t$ and $q$.

We first show that $q\in Q$. Otherwise, let $q=e_j$ for some
$j\in[m]$. Choose $b\in\col(Y_q)\cap\{a,i\}$ and let
$\{c\}=\{a,i\}\setminus\{b\}$. By the assertion following
Definition~\ref{def:triple}, there exists a bijection
$\phi_j:E(C)\setminus\{t,q\}\to[n]\setminus\{a,i\}$ such that
$\phi_j(e)\in\col(e)$ for each $e\in E(C)\setminus\{t,q\}$.
Since $X_q\in E(G_c)$ and $Y_q\in E(G_b)$, by letting $\phi_j(X_q)=c$
and $\phi_j(Y_q)=b$, we obtain a rainbow Hamiltonian cycle $C'$
in ${\bf{G}}$, a contradiction. Thus $q\in Q$.

Let $\phi_{X_q}(X_q)=i$ and $\phi_{X_q}(e)=\phi(e)$ for each
$e\in E(C)\setminus\{t,q\}$. Then $\phi_{X_q}$ is a bijection from
$E(C')\setminus\{Y_q\}$ to $[n]\setminus\{k\}$. Since
$\phi_{X_q}(e_1)=a\in\col(X_q)$, the ordering $X_q,e_1,\ldots,e_m$ of
the edges of $R\cup\{X_q\}$ satisfies \textup{(ii)} of
Definition~\ref{def:triple}. Thus
$\bigl(R\cup\{X_q\},Y_q,Q\setminus\{q\}\bigr)$ is a triple on $C'$.
By the maximality of $|R|$, we have $s_i(Y_q)<n$, which implies
$i\in\col(Y_q)$. Therefore, $i\in\col(X_q)\cap\col(Y_q)$. Since
$i\notin\col(t)$, $t$ and $q$ have no common end. Note that if
$a\in\col(Y_q)$, then by interchanging the roles of $X_q$ and $Y_q$,
we also have $s_i(X_q)<n$.

Now we show that $a\in\col(q)$. Suppose to the contrary that
$a\notin\col(q)$. We distinguish the following two cases.

\noindent\textbf{Case 1.} $a\notin\col(Y_q)$.

By \eqref{eq:layer-ore}, we have $s_a(Y_q)\ge n$. Let $D=Y_q$ and
$Z=X_q$.

\medskip
\noindent\textbf{Case 2.} $a\in\col(Y_q)$.

Since $(R,t,Q)$ is good, we have $s_a(t)\ge n$. Moreover,
$a\notin\col(q)$ implies $s_a(q)\ge n$. By \eqref{eq:conserve},
we obtain $s_a(X_q)+s_a(Y_q)=s_a(t)+s_a(q)\ge2n$.
Thus, there exists $D\in\{X_q,Y_q\}$ such that $s_a(D)\ge n$. Let $Z$
be the other edge.

In both cases, we have $s_a(D)\ge n$ and
$\{a,i\}\subseteq\col(Z)$. Let $Q'=(Q\setminus\{q\})\cup\{Z\}$,
$\phi_Z(Z)=i$ and $\phi_Z(e)=\phi(e)$ for each
$e\in E(C)\setminus\{t,q\}$. Then $\phi_Z$ is a bijection from
$E(C')\setminus\{D\}$ to $[n]\setminus\{k\}$. With the original
ordering of $R$, $(R,D,Q')$ is a good triple on $C'$ since
$\phi_Z(e_1)=a$ and $s_a(D)\ge n$. Note that $Z\notin E(C)$
since $t$ and $q$ have no common end. Let
$F'=\{e\in Q':a\in\col(e)\}$. Since $a\notin\col(q)$ and
$a\in\col(Z)$, we have $F'=F\cup\{Z\}$, which implies
$|F'|=|F|+1$, a contradiction to the maximality of $|F|$.
Therefore, $a\in\col(q)$ and thus $q\in F$.

We now consider the ordering $q,e_1,\ldots,e_m$ of the edges of
$R\cup\{q\}$ with the original bijection $\phi$. Since
$\phi(e_1)=a\in\col(q)$, it follows that
$\bigl(R\cup\{q\},t,Q\setminus\{q\}\bigr)$ is a triple on $C$.
By the maximality of $|R|$, we have $s_k(t)<n$, which implies
$k\in\col(t)$. If $i\in\col(q)$, then $C$ is a rainbow Hamiltonian
cycle in ${\bf{G}}$ with $q\in E(G_i)$ and $t\in E(G_k)$,
a contradiction. Thus $i\notin\col(q)$.

If $B(q)=4$, then $a\in\col(Y_q)$, and thus $s_i(X_q)<n$ and
$s_i(Y_q)<n$. On the other hand, since $i\notin\col(t)\cup\col(q)$,
by \eqref{eq:conserve} we have $s_i(X_q)+s_i(Y_q)=s_i(t)+s_i(q)\ge2n$,
a contradiction. Therefore, $B(q)=3$.

Since $i\in\col(X_q)\cap\col(Y_q)$, if $k\in\col(X_q)$, then $C'$ is a
rainbow Hamiltonian cycle in ${\bf{G}}$ with $X_q\in E(G_k)$ and
$Y_q\in E(G_i)$, a contradiction. Similarly, $k\notin\col(Y_q)$.
Thus $k\notin\col(X_q)\cup\col(Y_q)$. By \eqref{eq:layer-ore} and
\eqref{eq:conserve}, we obtain
$s_k(q)=s_k(X_q)+s_k(Y_q)-s_k(t)\ge2n-s_k(t)>n$. This completes the proof of Claim \ref{cl:switch}.
\end{proof}

By Claim~\ref{cl:switch}, we have $B(q)\le3$ for each
$q\in E(C)\setminus\{t\}$. By~\eqref{eq:cut-total}, the sum of
these $n-1$ integers is at least $2n$. Hence $B(q)=3$ for some
edge $q$. If there exists only one such edge, then
$\sum_{e\in E(C)\setminus\{t\}} B(e)\le3+2(n-2)=2n-1$,
a contradiction to \eqref{eq:cut-total}. Thus, there exist two
distinct edges $q,r\in F$ such that $B(q)=B(r)=3$. Let
$k=\phi(q)$ and $\ell=\phi(r)$. By Claim~\ref{cl:switch}, we have
$s_k(t)<n$ and $s_\ell(t)<n<s_\ell(r)$, which imply
$k,\ell\in\col(t)$.

Let $R^*=R\cup\{q,t\}$ and $Q^*=Q\setminus\{q,r\}$. Define a
bijection $\phi^*:E(C)\setminus\{r\}\to[n]\setminus\{i\}$ by
letting $\phi^*(t)=\ell$ and $\phi^*(e)=\phi(e)$ for each
$e\in E(C)\setminus\{t,r\}$. Since $\phi^*(q)=k\in\col(t)$ and
$\phi^*(e_1)=a\in\col(q)$, the ordering $t,q,e_1,\ldots,e_m$ of
the edges of $R^*$ satisfies \textup{(ii)} of
Definition~\ref{def:triple}. Thus $(R^*,r,Q^*)$ is a triple.
Moreover, $\phi^*(t)=\ell$ and $s_\ell(r)>n$, which imply that
$(R^*,r,Q^*)$ is good. Then $|R^*|=|R|+2$, a contradiction to the
maximality of $|R|$.

Therefore, ${\bf{G}}$ contains a rainbow Hamiltonian cycle.
\end{proof}

\section{Proof of Theorem~\ref{thm:spectrum}}\label{sec:descent}

By Theorem~\ref{thm:ham}, ${\bf{G}}$ contains a rainbow $n$-cycle.
To prove Theorem~\ref{thm:spectrum}, we first give the following
lemma.

\begin{lemma}\label{lem:descent}
Let $C$ be a rainbow $r$-cycle in ${\bf{G}}$, where $r\in[4,n]$.
If there is no rainbow $(r-1)$-cycle $C'$ in ${\bf{G}}$ such that
$|V(C')\setminus V(C)|\le2$, then $n$ is even and
$G_1=\cdots=G_n=K_{n/2,n/2}$.
\end{lemma}
\begin{proof}
Let $C=v_1v_2\cdots v_rv_1$ be a rainbow $r$-cycle in ${\bf{G}}$ with
a corresponding injection $\phi:E(C)\to[n]$. Let
$e_i=v_iv_{i+1}$ and $a_i=\phi(e_i)$ for each $i\in[r]$, where
the subscripts are taken modulo $r$. Suppose that there is no
rainbow $(r-1)$-cycle in ${\bf{G}}$ containing at most two vertices
outside $V(C)$.

If $r=n$, let $b_i=a_{i+1}$ for each $i\in[r]$. If $r<n$, choose
an arbitrary $b\in[n]\setminus\im(\phi)$ and let $b_i=b$ for
each $i\in[r]$. Note that $P_i=v_{i+2}Cv_i$ is a rainbow
$(r-1)$-path in ${\bf{G}}$ and $\{a_i,b_i\}\cap\phi(E(P_i))=\emptyset$.
Thus $v_iv_{i+2}\notin E(G_{a_i})\cup E(G_{b_i})$. Otherwise,
$v_{i+2}Cv_iv_{i+2}$ is a rainbow $(r-1)$-cycle in ${\bf{G}}$, a
contradiction. For each $i\in[r]$ and $S\subseteq V$, let
$D_i(S)=\sum_{c\in\{a_i,b_i\}}
\bigl(d_{G_c}(v_i,S)+d_{G_c}(v_{i+2},S)\bigr)$.
Since $\sigma_2(G_{a_i})\ge n$ and $\sigma_2(G_{b_i})\ge n$,
we have
\begin{equation}\label{eq:lowerD}
 D_i(V)=s_{a_i}(v_iv_{i+2})+s_{b_i}(v_iv_{i+2})\ge2n.
\end{equation}

\begin{claim}\label{cl:all}
For each $e\in E(C)$, $\col(e)=[n]$.
\end{claim}
\begin{proof}
Fix $i\in[r]$. For each $j\in[i+2,i+r-1]$, we have
$\chi_{a_i}(v_iv_j)+\chi_{b_i}(v_{i+2}v_{j+1})\le1$ and
$\chi_{b_i}(v_iv_j)+\chi_{a_i}(v_{i+2}v_{j+1})\le1$.
Otherwise, $v_{i+2}Cv_jv_iC^{-}v_{j+1}v_{i+2}$ is a rainbow $(r-1)$-cycle
in ${\bf{G}}$ with vertex set $V(C)\setminus\{v_{i+1}\}$, a contradiction.
Adding these two inequalities, we obtain
\begin{equation}\label{eq:internal-cut}
 \sum_{c\in\{a_i,b_i\}}\bigl(\chi_c(v_iv_j)+\chi_c(v_{i+2}v_{j+1})\bigr)
 \le2.
\end{equation}
Note that $P_i=v_{i+2}v_{i+3}\cdots v_{i+r}$, where $v_{i+r}=v_i$.
Summing \eqref{eq:internal-cut} over all
$j\in[i+2,i+r-1]$, we obtain $D_i(V(P_i))\le2(r-2)$. Thus
\begin{equation}\label{eq:internalD}
 D_i(V(C))=D_i(V(P_i))+D_i(\{v_{i+1}\})\le2(r-2)+4=2r.
\end{equation}

Now we consider the vertices outside $V(C)$ when $r<n$. Let
$z\in V\setminus V(C)$. For each $i\in[r]$, we have
\begin{align}
 \chi_{a_i}(zv_i)+\chi_b(zv_{i+3})&\le1,\label{eq:external-one}\\
 \chi_{a_i}(zv_{i+2})+\chi_b(zv_{i-1})&\le1.\label{eq:external-two}
\end{align}
If \eqref{eq:external-one} does not hold, then $v_i z v_{i+3}Cv_i$
is a rainbow $(r-1)$-cycle in ${\bf{G}}$ with $zv_i\in E(G_{a_i})$ and
$zv_{i+3}\in E(G_b)$. If \eqref{eq:external-two} does not hold,
then $v_{i-1}zv_{i+2}Cv_{i-1}$ is a rainbow $(r-1)$-cycle in
${\bf{G}}$ with $zv_{i+2}\in E(G_{a_i})$ and $zv_{i-1}\in E(G_b)$.
In both cases, $e_i$ is not on the new cycle and $z$ is the only
vertex of the new cycle outside $V(C)$, a contradiction.

Since $b_i=b$ for each $i\in[r]$, we have
\[
 \sum_{i=1}^r\bigl(\chi_b(zv_{i+3})+\chi_b(zv_{i-1})\bigr)
 =2d_{G_b}(z,C)
 =\sum_{i=1}^r\bigl(\chi_b(zv_i)+\chi_b(zv_{i+2})\bigr).
\]
Thus, by summing \eqref{eq:external-one} and
\eqref{eq:external-two} over all $i\in[r]$, we obtain
\begin{equation}\label{eq:externalD}
 \sum_{i=1}^r D_i(\{z\})\le2r.
\end{equation}

By \eqref{eq:lowerD}, \eqref{eq:internalD} and \eqref{eq:externalD},
we have
\[
 \begin{aligned}
 2nr\le\sum_{i=1}^rD_i(V)
 &=\sum_{i=1}^rD_i(V(C))
      +\sum_{z\in V\setminus V(C)}\sum_{i=1}^rD_i(\{z\})\\
 &\le2r^2+2r(n-r)=2nr.
 \end{aligned}
\]
Note that the sum over $V\setminus V(C)$ is zero when $r=n$.
Since both bounds are equal to $2nr$, equality holds in
\eqref{eq:internalD} for each $i\in[r]$ and in \eqref{eq:externalD}
for each $z\in V\setminus V(C)$.

For each $z\in V\setminus V(C)$, we obtained \eqref{eq:externalD}
by adding the $2r$ inequalities in \eqref{eq:external-one} and
\eqref{eq:external-two} over all $i\in[r]$. The left-hand sides
sum to $2r$ and each is at most $1$. Hence equality holds in
both \eqref{eq:external-one} and \eqref{eq:external-two} for
each $i\in[r]$.

For each $i\in[r]$, equality in \eqref{eq:internalD} implies that
$D_i(V(P_i))=2(r-2)$ and $D_i(\{v_{i+1}\})=4$. Since
$D_i(V(P_i))$ is the sum of $r-2$ terms, each at most $2$ by
\eqref{eq:internal-cut}, equality holds in \eqref{eq:internal-cut}
for each $j\in[i+2,i+r-1]$. Moreover, each of the four terms
in $D_i(\{v_{i+1}\})$ is at most $1$ and hence must be equal
to $1$. Thus
\begin{equation}\label{eq:recolor}
 \{a_i,b_i\}\subseteq\col(e_i)\cap\col(e_{i+1})
 \qquad\text{for each }i\in[r].
\end{equation}
The above argument holds for any injection $\phi:E(C)\to[n]$
such that $\phi(e)\in\col(e)$ for each $e\in E(C)$ and, when
$r<n$, for any $b\in[n]\setminus\im(\phi)$.

By \eqref{eq:recolor}, $\phi(e_i)\in\col(e_{i+1})$ for each
$i\in[r]$. Define $\phi':E(C)\to[n]$ by letting
$\phi'(e_{i+1})=\phi(e_i)$ for each $i\in[r]$. Then $\phi'$ is an
injection with $\im(\phi')=\im(\phi)$ and $\phi'(e)\in\col(e)$
for each $e\in E(C)$. Since \eqref{eq:recolor} holds for each
such injection, we may repeat this argument. For each $i\in[r]$ and
$0\le k\le r-1$, the color of $e_{i+k}$ after $k$ such steps is
$\phi(e_i)$.
Thus $\im(\phi)\subseteq\col(e)$ for each $e\in E(C)$.
If $r<n$, then by \eqref{eq:recolor}, $b\in\col(e)$ for each
$b\in[n]\setminus\im(\phi)$ and each $e\in E(C)$. Therefore,
$\col(e)=[n]$ for each $e\in E(C)$.
\end{proof}

\begin{claim}\label{cl:parts}
$r$ is even and $G_1[V(C)]=\cdots=G_n[V(C)]=K_{A_0,B_0}$, where
$A_0$ and $B_0$ are the sets of vertices of $C$ with odd and
even indices, respectively.
\end{claim}
\begin{proof}
Fix $i\in[r]$ and let $\alpha,\beta\in[n]$ be distinct. By
Claim~\ref{cl:all}, if $r=n$, we may choose a bijection
$\phi:E(C)\to[n]$ such that $\phi(e_i)=\alpha$ and
$\phi(e_{i+1})=\beta$. If $r<n$, let $b=\beta$ and choose an
injection $\phi:E(C)\to[n]$ such that $\phi(e_i)=\alpha$ and
no edge of $C$ is colored $b$ under $\phi$. In both cases, we have
$a_i=\alpha$ and $b_i=\beta$.

For any fixed $j\in[i+2,i+r-1]$, let
$h_c=\chi_c(v_iv_j)+\chi_c(v_{i+2}v_{j+1})$ for each $c\in[n]$.
As shown in the proof of Claim~\ref{cl:all}, equality holds in
\eqref{eq:internal-cut} for any such injection $\phi$. Thus
$h_\alpha+h_\beta=2$ for any two distinct colors
$\alpha,\beta\in[n]$. Taking $\gamma\in[n]\setminus\{\alpha,\beta\}$,
we obtain $h_\alpha+h_\gamma=h_\beta+h_\gamma=2$, which implies
$h_\alpha=h_\beta=1$. Thus $h_c=1$ for each $c\in[n]$.
Taking $j=i+d$, we have
$\chi_c(v_iv_{i+d})=1-\chi_c(v_{i+2}v_{i+d+1})$ for each
$i\in[r]$, $c\in[n]$ and $d\in[2,r-1]$.
Note that $|v_iCv_{i+d}|=d+1$ and $|v_{i+2}Cv_{i+d+1}|=d$.

Fix $c\in[n]$. We prove by induction on $d\in[r-1]$ that for
each $i\in[r]$, $v_iv_{i+d}\in E(G_c)$ if and only if $d$ is odd.
The assertion holds for $d=1$ by Claim~\ref{cl:all}.
Let $2\le d\le r-1$ and suppose that the assertion holds for
$d-1$ and every $i\in[r]$. Since $v_{i+d+1}=v_{(i+2)+(d-1)}$,
we may apply the induction hypothesis with $v_{i+2}$ as the
initial vertex. Thus $v_{i+2}v_{i+d+1}\in E(G_c)$ if and only
if $d-1$ is odd. It follows from
$\chi_c(v_iv_{i+d})=1-\chi_c(v_{i+2}v_{i+d+1})$ that
$v_iv_{i+d}\in E(G_c)$ if and only if $d-1$ is even, that is,
if and only if $d$ is odd.
Since $v_iv_{i+r-1}=v_iv_{i-1}\in E(G_c)$, $r-1$ is odd, which
implies that $r$ is even. Therefore, $G_c[V(C)]=K_{A_0,B_0}$ for
each $c\in[n]$.
\end{proof}

\begin{claim}\label{cl:outside}
For each $z\in V\setminus V(C)$, either $N_{G_c}(z,C)=A_0$ for all
$c\in[n]$ or $N_{G_c}(z,C)=B_0$ for all $c\in[n]$.
\end{claim}
\begin{proof}
Let $z\in V\setminus V(C)$ and let $\alpha,\beta\in[n]$ be distinct.
Since $r<n$, by Claim~\ref{cl:all}, for each $i\in[r]$ we may
choose an injection $\phi_i:E(C)\to[n]$ such that
$\phi_i(e_i)=\alpha$ and $\beta\notin\im(\phi_i)$. Taking
$b=\beta$ and applying the equality in \eqref{eq:external-one}
to $\phi_i$, we have
$\chi_\alpha(zv_i)+\chi_\beta(zv_{i+3})=1$ for each $i\in[r]$.
Note that although the injection $\phi_i$ may depend on $i$,
the colors $\alpha$ and $\beta$ are fixed. Thus, summing over
all $i\in[r]$, we obtain
$d_{G_\alpha}(z,C)+d_{G_\beta}(z,C)=r$. Moreover, for any two
distinct colors $\alpha_1,\alpha_2\in[n]$, choose
$\beta\in[n]\setminus\{\alpha_1,\alpha_2\}$. Then
$\chi_{\alpha_1}(zv_i)=1-\chi_\beta(zv_{i+3})=\chi_{\alpha_2}(zv_i)$
for each $i\in[r]$, which implies that
$N_{G_1}(z,C)=\cdots=N_{G_n}(z,C)$. Thus $d_{G_c}(z,C)=r/2$
for each $c\in[n]$.

If there exist $u\in A_0$ and $v\in B_0$ such that
$u,v\in N_{G_1}(z,C)$, then by Claim~\ref{cl:parts} we may choose
an $(r-2)$-path $P$ joining $u$ and $v$ in $K_{A_0,B_0}$ with
$(r-2)/2$ vertices in each part. Since $\col(e)=[n]$ for each
$e\in E(zuPvz)$, $zuPvz$ is a rainbow $(r-1)$-cycle in ${\bf{G}}$
containing only one vertex outside $V(C)$, a contradiction.
Therefore, the common neighborhood of $z$ on $C$ is either
$A_0$ or $B_0$.
\end{proof}

Let $A=A_0\cup\{z\in V\setminus V(C):N_{G_1}(z,C)=B_0\}$ and
$B=V\setminus A$. By Claim~\ref{cl:outside}, we have
$B=B_0\cup\{z\in V\setminus V(C):N_{G_1}(z,C)=A_0\}$. Now we show
that both $A$ and $B$ are independent sets in $G_c$ for each
$c\in[n]$.
Otherwise, without loss of generality, we may assume that there
exist $z,z'\in A$ such that $zz'\in E(G_c)$ for some $c\in[n]$.
By Claims~\ref{cl:parts} and~\ref{cl:outside}, $z,z'\in A\setminus A_0$.
Since $r$ is even, $v_2,v_{r-2}\in B_0$. By Claims~\ref{cl:all}
and~\ref{cl:outside}, we have $\col(e)=[n]$ for each
$e\in E(zv_2Cv_{r-2}z')$. Assign color $c$ to $zz'$ and distinct
colors in $[n]\setminus\{c\}$ to the $r-2$ edges of $zv_2Cv_{r-2}z'$.
Then $C'=zv_2Cv_{r-2}z'z$ is a rainbow $(r-1)$-cycle in ${\bf{G}}$
with $V(C')\setminus V(C)=\{z,z'\}$, a contradiction.

Without loss of generality, let $|A|\ge|B|$. For each $c\in[n]$
and any two distinct vertices $u,v\in A$, we have
$n\le\sigma_2(G_c)\le d_{G_c}(u)+d_{G_c}(v)\le2|B|\le n$.
It follows that $|A|=|B|=n/2$ and $d_{G_c}(u)=|B|$ for each
$u\in A$ and $c\in[n]$. Therefore, $G_1=\cdots=G_n=K_{A,B}$.
\end{proof}

\begin{proof}[Proof of Theorem~\ref{thm:spectrum}]
By Theorem~\ref{thm:ham}, there exists a rainbow $n$-cycle in
${\bf{G}}$. If $n=3$, then clearly ${\bf{G}}$ is rainbow pancyclic.
Now we assume that $n\ge4$ and ${\bf{G}}$ is not rainbow pancyclic.
Let $k$ be the largest integer in $[3,n-1]$ such that ${\bf{G}}$
contains no rainbow $k$-cycle. Then ${\bf{G}}$ contains a rainbow
$(k+1)$-cycle. By Lemma~\ref{lem:descent}, we obtain that $n$ is
even and $G_1=\cdots=G_n=K_{n/2,n/2}$. This completes the proof of Theorem~\ref{thm:spectrum}.
\end{proof}

\section{Concluding remarks}\label{sec:conclusion}

\begin{remark}\label{rem:degree}
The degree sum condition in Theorem~\ref{thm:spectrum} is best
possible. Let $G$ be the graph obtained from $K_{n-1}$ by adding
a new vertex $v$ and joining $v$ to exactly one vertex of $K_{n-1}$.
Let $G_1=\cdots=G_n=G$. Clearly, $\sigma_2(G_i)=1+(n-2)=n-1$
for each $i\in[n]$. Since $d_G(v)=1$, ${\bf{G}}$ contains no rainbow
Hamiltonian cycle. Li and Li~\cite{LiLiOre} used the same example
to show that the bound in Theorem~\ref{thm:ham} is sharp.

On the other hand, if $\sigma_2(G_i)\ge n+1$ for each $i\in[n]$,
then ${\bf{G}}$ is rainbow pancyclic by Theorem~\ref{thm:spectrum}
since $\sigma_2(K_{n/2,n/2})=n$ for even $n\ge4$.
\end{remark}

\begin{remark}\label{rem:outside}
The bound $|V(C')\setminus V(C)|\le2$ in Lemma~\ref{lem:descent}
is also best possible. Let $r\ge4$ be an even integer and let
$n=r+4$. Let $G$ be obtained from $K_{n/2,n/2}$ with vertex
bipartition $(A,B)$ by adding an edge $zz'$ with $z,z'\in A$.
Let $G_1=\cdots=G_n=G$. Then $\sigma_2(G_i)\ge n$ for each
$i\in[n]$. Since $|A\setminus\{z,z'\}|=r/2$ and $|B|=r/2+2$,
there exists a rainbow $r$-cycle $C$ in ${\bf{G}}$ with
$z,z'\notin V(C)$. Note that every odd cycle in $G$ contains
$zz'$. Thus for any rainbow $(r-1)$-cycle $C'$ in ${\bf{G}}$, we have
$\{z,z'\}\subseteq V(C')\setminus V(C)$, which implies
$|V(C')\setminus V(C)|\ge2$.
\end{remark}
\section*{Declaration on the Use of AI}
\noindent
The authors used models in the GPT-6 series to assist in developing proof strategies,
checking proofs, and improving the exposition. The authors take full responsibility
for the content of the paper.

\end{document}